\documentclass[11pt,a4paper]{article}
\usepackage[a4paper,margin=22mm,top=19mm,bottom=20mm]{geometry}

\usepackage[T1]{fontenc}
\usepackage{amsmath,amsthm}
\usepackage[type1]{newpxtext}
\usepackage{newpxmath}
\usepackage{microtype,tikz}
\usetikzlibrary{calc,patterns.meta}

\tikzset{
 fc/.style={draw=black,line width=.55pt},
 gamma/.style={draw=black,line width=1.15pt,line cap=round,line join=round},
 hypo/.style={draw=black,line width=.8pt,dash pattern=on 4pt off 2.2pt},
 guide/.style={draw=black,line width=.35pt,densely dotted},
 lead/.style={draw=black,line width=.35pt},
 rangle/.style={draw=black,line width=.4pt},
 axis/.style={draw=black,line width=.4pt},
 frame/.style={draw=black,line width=.3pt},
 ticks/.style={draw=black,line width=.35pt},
 dot/.style={circle,fill=black,inner sep=1.2pt},
 lab/.style={font=\footnotesize,inner sep=1.4pt,text=black},
 tick/.style={lab,anchor=north},
 tickc/.style={lab,anchor=center},
 hatch/.style={pattern={Lines[angle=45,distance=3.4pt,line width=.3pt]}},
 ptitle/.style={font=\footnotesize\bfseries,anchor=west,inner sep=0pt,text=black}}

\usepackage{caption,enumitem,needspace,float}
\usepackage[hidelinks]{hyperref}
\hypersetup{pdftitle={Why sqrt(2) has no Ford circle},pdfauthor={Oleg N. Kirillov}}
\newtheorem*{lemma}{Lemma}\newtheorem*{theorem}{Theorem}
\AtBeginDocument{\medmuskip=4mu plus 2mu minus 2mu\thickmuskip=5mu plus 3mu minus 1mu\binoppenalty=10000}
\makeatletter\renewcommand\section{\@startsection{section}{1}{\z@}{-3ex \@plus -1ex \@minus -.2ex}{1.2ex \@plus .2ex}{\normalfont\normalsize\bfseries}}\makeatother

\AtBeginDocument{\setlength{\abovedisplayskip}{8pt plus 2pt minus 3pt}\setlength{\belowdisplayskip}{8pt plus 2pt minus 3pt}\setlength{\abovedisplayshortskip}{3pt plus 2pt}\setlength{\belowdisplayshortskip}{6pt plus 2pt minus 1pt}}
\newcommand{\ChainFigure}{%
\begin{tikzpicture}[x=1cm,y=1cm]
\begin{scope}[x=1.705882353cm,y=1.705882353cm]
\node[ptitle] at (0,1.9051724138) {(a) The whole semicircle};
\begin{scope}\clip (0,0) rectangle (3.4,1.7586206897);
\draw[fc] (2.62,0.5) circle[radius=0.5];
\draw[fc] (3.12,0.125) circle[radius=0.125];
\draw[fc] (3.02,0.02) circle[radius=0.02];
\draw[gamma] (3.03421356,0) arc[start angle=0,end angle=180,radius=1.4142135624];
\draw[frame] (2.57,0) rectangle (3.27,0.256098);
\end{scope}
\draw[axis] (0,0) -- (3.4,0);
\node[dot] at (0.205786,0) {};
\node[tick] at (0.205786,-0.03) {$-\sqrt2$};
\node[dot] at (1.62,0) {};
\node[tick] at (1.62,-0.03) {$O$};
\node[dot] at (3.034214,0) {};
\node[tick] at (3.034214,-0.03) {$\sqrt2$};
\node[dot] at (2.62,1) {};
\node[lab,anchor=south west] at (2.69,1.03) {$T_{-1}=(1,1)$};
\node[dot,inner sep=.9pt] at (3.02,0.2) {};
\node[lab] at (0.50,1.24) {$\Gamma$};
\end{scope}
\begin{scope}[shift={(6.6,0)},x=11.714285714cm,y=11.714285714cm]
\node[ptitle] at (0,0.2774390244) {(b) The contact points};
\begin{scope}\clip (0,0) rectangle (0.7,0.25609756);
\draw[fc] (0.05,0.5) circle[radius=0.5];
\draw[fc] (0.55,0.125) circle[radius=0.125];
\draw[fc] (0.45,0.02) circle[radius=0.02];
\draw[gamma] (0.4642135624,0) arc[start angle=0,end angle=10.4331578964,radius=1.4142135624];
\draw[guide] (0.45,0) -- (0.45,0.2);
\end{scope}
\draw[frame] (0,0) rectangle (0.7,0.25609756);
\draw[axis] (0,0) -- (0.7,0);
\node[dot] at (0.45,0.2) {};
\node[dot] at (0.4637931,0.03448276) {};
\node[dot] at (0.46421356,0) {};
\node[lab] at (0.13,0.115) {$C(1)$};
\node[lab] at (0.595,0.105) {$C(\frac32)$};
\node[lab] at (0.33,0.03) {$C(\frac75)$};
\draw[lead] (0.357,0.029) -- (0.43120615,0.0268404);
\node[lab] at (0.403,0.191) {$T_0$};
\node[lab] at (0.404,0.236) {$\Gamma$};
\node[lab] at (0.55,0.046) {$T_1$};
\draw[lead] (0.539,0.0445) -- (0.4667931,0.03478276);
\draw[ticks] (0.05,0) -- (0.05,-0.004);
\node[tickc] at (0.05,-0.0215) {$1$};
\draw[ticks] (0.45,0) -- (0.45,-0.004);
\node[tickc] at (0.45,-0.0215) {$\frac75$};
\draw[ticks] (0.55,0) -- (0.55,-0.004);
\node[tickc] at (0.55,-0.0215) {$\frac32$};
\draw[ticks] (0.46421356,0) -- (0.46421356,-0.004);
\node[tickc] at (0.503,-0.0215) {$\sqrt2$};
\draw[lead] (0.4647,-0.0045) -- (0.4900,-0.0165);
\end{scope}
\path[use as bounding box] (0,-.62) rectangle (14.9,3.48);
\end{tikzpicture}}
\newcommand{\ObstructionFigure}{%
\begin{tikzpicture}[x=1cm,y=1cm]
\begin{scope}[x=2.659574468cm,y=2.659574468cm]
\node[ptitle] at (0,1.6168) {(a) Orthogonal circles};
\begin{scope}\clip (0,0) rectangle (2.35,1.5228);
\draw[hypo] (1.49421356,0.7) circle[radius=0.7];
\draw[gamma] (1.49421356,0) arc[start angle=0,end angle=95,radius=1.4142135624];
\draw[guide] (0.08,0) -- (0.93761545,1.12449799) -- (1.49421356,0.7) -- (1.49421356,0);
\draw[rangle] (0.89213353,1.06486248) -- (0.95176904,1.01938055) -- (0.99725097,1.07901606);
\draw[rangle] (1.41921356,0) -- (1.41921356,0.075) -- (1.49421356,0.075);
\end{scope}
\draw[axis] (0,0) -- (2.35,0);
\node[dot] at (0.08,0) {};
\node[dot] at (1.49421356,0) {};
\node[dot] at (1.49421356,0.7) {};
\node[dot] at (0.93761545,1.12449799) {};
\node[tick] at (0.08,-0.03) {$O$};
\node[tick] at (1.49421356,-0.03) {$P$};
\node[lab,anchor=west] at (1.54421356,0.7) {$A$};
\node[lab,anchor=south] at (0.91761545,1.19449799) {$Q$};
\node[lab] at (1.97421356,0.95) {$\partial\mathcal D$};
\node[lab] at (0.45,1.2) {$\Gamma$};
\node[lab,anchor=west] at (1.53421356,0.36) {$\rho$};
\end{scope}
\begin{scope}[shift={(7.25,0)},x=148cm,y=148cm]
\node[ptitle] at (0,0.0290540541) {(b) A forced overlap};
\begin{scope}\clip (0,0) rectangle (0.05,0.02736486);
\begin{scope}\clip (0.0252135624,0.0102040816) circle[radius=0.0102040816];
\path[hatch] (0.011,0.02) circle[radius=0.02];
\path[hatch] (0.0276666667,0.0034722222) circle[radius=0.0034722222];
\end{scope}
\draw[hypo] (0.0252135624,0.0102040816) circle[radius=0.0102040816];
\draw[fc] (0.011,0.02) circle[radius=0.02];
\draw[fc] (0.0276666667,0.0034722222) circle[radius=0.0034722222];
\draw[gamma] (0.0252135624,0) arc[start angle=0,end angle=1.1087357419,radius=1.4142135624];
\end{scope}
\draw[frame] (0,0) rectangle (0.05,0.02736486);
\draw[axis] (0,0) -- (0.05,0);
\node[dot] at (0.0252011834,0.0059171598) {};
\node[dot] at (0.0252135624,0) {};
\node[lab] at (0.0085,0.0165) {$C(\frac75)$};
\node[lab] at (0.0430,0.0035) {$C(\frac{17}{12})$};
\draw[lead] (0.0371,0.0035) -- (0.03114,0.0035);
\node[lab] at (0.0430,0.0175) {$\partial\mathcal D$};
\draw[lead] (0.0401,0.0175) -- (0.0329135031,0.0168999157);
\node[lab] at (0.0128,0.0066) {$T_2$};
\draw[lead] (0.0145,0.0064) -- (0.0249011834,0.0059171598);
\node[lab] at (0.0190,0.0245) {$\Gamma$};
\draw[lead] (0.0207,0.0241) -- (0.0248393064,0.0222);
\draw[ticks] (0.011,0) -- (0.011,-0.0004);
\node[tickc] at (0.011,-0.00205) {$\frac75$};
\draw[ticks] (0.0252135624,0) -- (0.0252135624,-0.0004);
\node[tickc] at (0.0252135624,-0.00205) {$P$};
\draw[ticks] (0.0276666667,0) -- (0.0276666667,-0.0004);
\node[tickc] at (0.0405,-0.00205) {$\frac{17}{12}$};
\draw[lead] (0.0280,-0.00045) -- (0.0389,-0.00160);
\end{scope}
\path[use as bounding box] (0,-.62) rectangle (14.85,4.53);
\end{tikzpicture}}

\begin{document}
\begin{figure}[H]
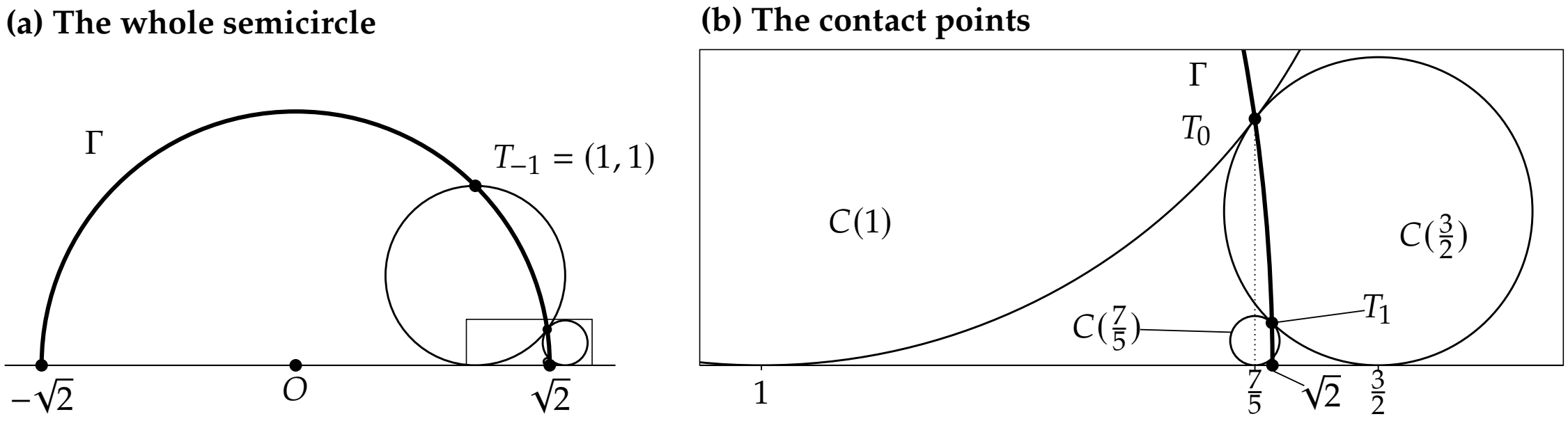
\centering\ChainFigure
\caption{(a) $\Gamma$ passes through $T_{-1}=(1,1)$, the top of $C(1)$. (b) The framed detail, with $T_0$ directly above $7/5$.}\label{fig:chain}
\end{figure}

\begin{center}{\Large\bfseries Why $\sqrt2$ has no Ford circle}\\[5pt]{\normalsize Oleg N. Kirillov, Northumbria University, UK}\end{center}\vspace{-3pt}
The Ford circles over $1$ and $3/2$ touch at $T_0=(7/5,1/5)$, and $(7/5)^2+(1/5)^2=2$. The circles over $3/2$ and $7/5$ touch at $T_1=(41/29,1/29)$, and again $41^2+1=2\cdot29^2$. Down the chain, the contact points $T_0,T_1,T_2,\ldots$ slide along the upper semicircle $\Gamma:x^2+y^2=2$, $y>0$, towards $(\sqrt2,0)$ (Figure~\ref{fig:chain}). If $\sqrt2$ were a fraction $a/b$, its own Ford circle would sit at that endpoint and would have to swallow $T_{b-1}$, which Ford circles never allow.

I noticed these points in 2018 while drawing the Ford circles over the convergents of $\sqrt2$ in Maple, and the argument below has been part of my lectures ever since. I have not found in print an irrationality proof that forces the contact point of two Ford circles into the disc of a third.

\paragraph{Ford circles and their contacts.}
For a reduced fraction $p/q$, $q>0$, let $C(p/q)$ be the circle with centre $(p/q,r_q)$ and radius $r_q=1/(2q^2)$. If $p/q\ne u/v$, the squared distance between centres is $\delta^2=(p/q-u/v)^2+(r_q-r_v)^2$, whence
\begin{equation}\label{eq:packing}
\delta^2-(r_q+r_v)^2=\frac{(pv-qu)^2-1}{q^2v^2}\ge0.
\end{equation}
Indeed, $pv-qu$ is a nonzero integer. Thus distinct Ford discs have disjoint interiors, and their boundaries touch exactly when $|pv-qu|=1$~\cite{Ford}. The contact point divides the line of centres in the ratio of the radii, giving
\[
T=\left(\frac{pq+uv}{q^2+v^2},\frac1{q^2+v^2}\right).
\]
Ford already gives this formula for the abscissa~\mbox{\cite[p.~592]{Ford}}; see also Kocik~\cite{Kocik} and Apostol~\mbox{\cite[\S5.5]{ApostolBook}}.

Start with $(p_0,q_0)=(1,1)$ and put $p_{n+1}=p_n+2q_n$, $q_{n+1}=p_n+q_n$. The fractions begin $1$, $3/2$, $7/5$, $17/12$. Since $(p+2q)^2-2(p+q)^2=-(p^2-2q^2)$, induction gives
\begin{equation}\label{eq:norm}
p_n^2-2q_n^2=(-1)^{n+1}.
\end{equation}
Hence every common divisor of $p_n$ and $q_n$ divides $1$, so all these fractions are in lowest terms. Also $p_nq_{n+1}-p_{n+1}q_n=p_n^2-2q_n^2=\pm1$, so consecutive circles touch by \eqref{eq:packing}. Since $p_{n+1}-q_{n+1}=q_n>0$, we have $p_n\ge q_n$. Positivity gives $q_{n+1}>q_n$, hence $q_n\ge n+1$.

Let $T_n=(x_n,y_n)$ be the contact point of $C(p_n/q_n)$ and $C(p_{n+1}/q_{n+1})$. That these points lie on $\Gamma$ is Pi\~na's theorem~\mbox{\cite[Theorem~3.1]{Pina}} for $k=2$, translated by $x\mapsto x+1$. The golden-ratio case appears in Ito's lecture notes~\mbox{\cite[\S3.3]{Ito}} and in Kocik~\cite{Kocik}; Ford~\cite{Ford1917} used the same semicircle with shrunken circles to prove Hurwitz's theorem. Related circles through points with Fibonacci-ratio coordinates appeared in this \emph{Gazette}~\cite{Sporn}. Here is a short proof. Write $(p,q)=(p_n,q_n)$ and $(p',q')=(p_{n+1},q_{n+1})$, so that $T_n=(N/H,1/H)$ with $N=pq+p'q'$ and $H=q^2+q'^2$. Lagrange's identity reads
\[
(pq+p'q')^2+(pq'-p'q)^2=(p^2+p'^2)(q^2+q'^2).
\]
The second term on the left is $1$ and the alternating signs in \eqref{eq:norm} give $p^2+p'^2=2(q^2+q'^2)$, so $T_n\in\Gamma$:
\begin{equation}\label{eq:locus}
x_n^2+y_n^2=\frac{p^2+p'^2}{q^2+q'^2}=2,\qquad y_n=\frac1{q_n^2+q_{n+1}^2}>0,\qquad x_n>0.
\end{equation}
Since $(N/H)^2+(1/H)^2=2$ means $N^2-2H^2=-1$, the semicircle is the negative Pell equation written in these coordinates.

\begin{figure}[H]
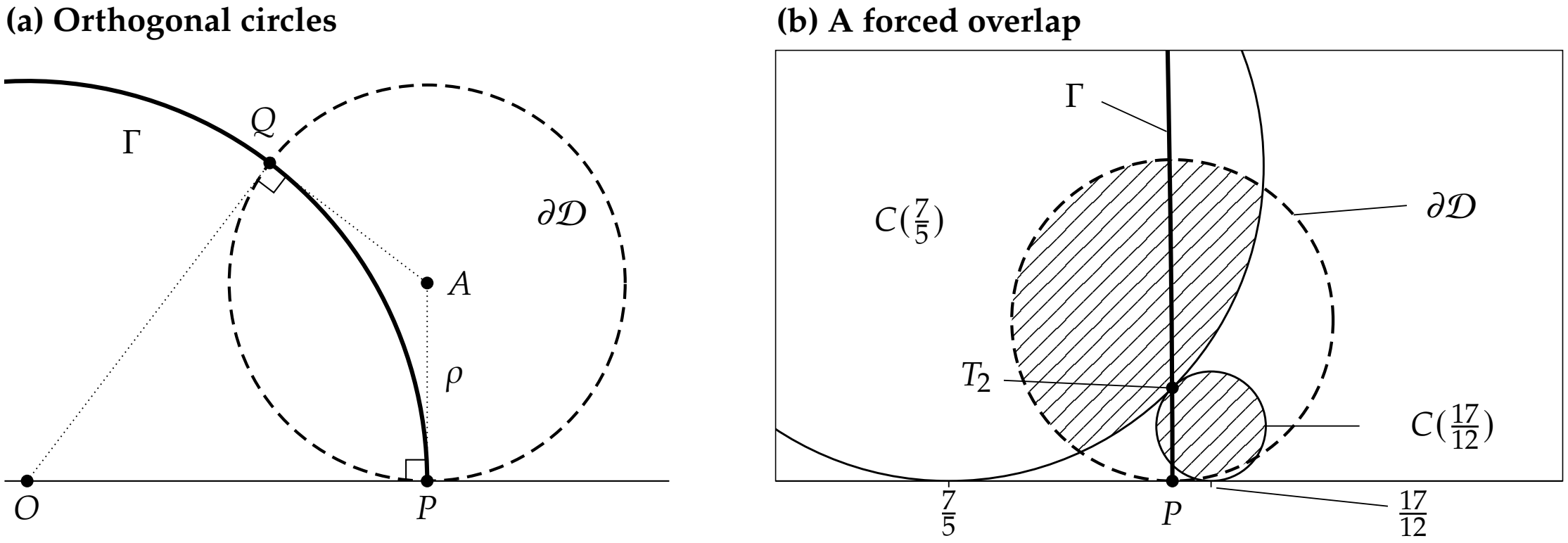
\centering\ObstructionFigure
\caption{(a) $\Gamma$ and $\partial\mathcal D$ meet at right angles. (b) Hatching marks the overlaps a Ford disc at $P$ would force.}\label{fig:obstruction}
\end{figure}

\Needspace{13\baselineskip}
\paragraph{The obstruction at the endpoint.}
Let $\alpha=\sqrt2$ and $O=(0,0)$. The semicircle $\Gamma$ ends at $P=(\alpha,0)$.
\begin{lemma}
Let $\mathcal D$ be an open disc of radius $\rho>0$ whose boundary is tangent to the horizontal axis at $P$, with centre above it. If $(x,y)\in\Gamma$, $x>0$ and $0<y<\rho$, then $(x,y)\in\mathcal D$.
\end{lemma}
\begin{proof}
The centre is $A=(\alpha,\rho)$, and membership means $(x-\alpha)^2+y^2<2\rho y$. Since $x^2+y^2=\alpha^2$,
\begin{equation}\label{eq:entry}
(x-\alpha)^2+y^2=2\alpha(\alpha-x)=\frac{2\alpha y^2}{\alpha+x}<2y^2<2\rho y,
\end{equation}
using $x>0$ and $0<y<\rho$.
\end{proof}
The boundary $\partial\mathcal D$ meets the circle $x^2+y^2=2$ orthogonally, since $OP\perp AP$. Their common chord $\alpha x+\rho y=\alpha^2$ meets $\Gamma$ again at $Q$, at height $2\alpha^2\rho/(\alpha^2+\rho^2)>\rho$ when $0<\rho<\alpha$. The short arc $PQ$ of $\Gamma$ starts inside $\mathcal D$ by the lemma and cannot leave before $Q$, since two circles meet at most twice (Figure~\ref{fig:obstruction}(a)).

\Needspace{8\baselineskip}
\begin{theorem}$\sqrt2$ is irrational.\end{theorem}
\begin{proof}
Suppose $\alpha=a/b$ in lowest terms, $b>0$. Its open Ford disc $\mathcal D$, bounded by $C(a/b)$, has radius $\rho=1/(2b^2)$. Choose $n=b-1$. By \eqref{eq:locus}, $T_n\in\Gamma$ and $x_n>0$. Since $q_n\ge b$ and $q_{n+1}>q_n$,
\[
0<y_n=\frac1{q_n^2+q_{n+1}^2}<\frac1{2b^2}=\rho.
\]
The lemma puts $T_n$ inside $\mathcal D$ (Figure~\ref{fig:obstruction}(b)). Yet $T_n$ is on $C(p_n/q_n)$, which must therefore differ from $\partial\mathcal D$. This contradicts \eqref{eq:packing}: distinct closed Ford discs can meet only on their boundaries.
\end{proof}

\paragraph{Where the contacts sit.}
In $T_n=(N/H,1/H)$ we have $N=p_{2n+2}$ and $H=q_{2n+2}$, so each contact point stands directly above a later fraction of the chain. Figure~\ref{fig:chain}(b) shows $T_0$ above $7/5$. No property of $\sqrt2$ is needed: induction shows that
\[
M=\begin{pmatrix}1&2\\1&1\end{pmatrix}\quad\text{has powers}\quad M^k=\begin{pmatrix}p_{k-1}&2q_{k-1}\\q_{k-1}&p_{k-1}\end{pmatrix}\qquad(k\ge1).
\]
The first columns of $M^{2n+3}=M^{n+1}M^{n+2}$ give
\[
p_{2n+2}=p_np_{n+1}+2q_nq_{n+1},\qquad q_{2n+2}=q_np_{n+1}+p_nq_{n+1},
\]
and substituting the recurrence turns the right-hand sides into $p_nq_n+p_{n+1}q_{n+1}$ and $q_n^2+q_{n+1}^2$. For example, \mbox{$T_2=(239/169,1/169)$}.

Running the recurrence backwards gives $(p_{-1},q_{-1})=(1,0)$. With the usual convention that the line $y=1$ is the Ford `circle' of $1/0$~\mbox{\cite[p.~590]{Ford}}, the contact formula with $q=0$ gives $T_{-1}=(1,1)$, the top of $C(1)$. Indeed, $1^2+1^2=2$ (Figure~\ref{fig:chain}(a)).

\paragraph{Comparison and extensions.}
The usual Ford picture uses the vertical $x=\alpha$: \eqref{eq:norm} and $p_n\ge q_n$ give $|\alpha-p_n/q_n|<1/(2q_n^2)$, so this line crosses every chain circle. Rationality would instead give $|a/b-p_n/q_n|\ge1/(bq_n)$, the inequality $|pv-qu|\ge1$ behind \eqref{eq:packing}, since the fractions are distinct by \eqref{eq:norm}. The two bounds conflict once $2q_n\ge b$. The semicircle needs no such approximation bound, only the circle inequality \eqref{eq:entry}. For other geometric proofs see Apostol~\cite{Apostol2000} and Conway and Shipman~\cite{Conway}. The related interval picture of Kac and Ulam~\mbox{\cite[pp.~6--7]{Kac}} leaves $\sqrt2/2$ outside the intervals of length $1/(2b^2)$ centred at reduced $a/b\in(0,1)$.

The argument needs only circle equations, coprime integers and induction, so it suits sixth-form and first-year university students. Here are four questions to try.
\begin{enumerate}[label=(\roman*),leftmargin=2.2em,itemsep=1pt,topsep=3pt,parsep=0pt]
\item Find the circle centred on the axis through $T_{-1}=(1,1)$ and $T_0=(7/5,1/5)$. Does $T_1$ lie on it? \emph{Hint:} their perpendicular bisector is $x=2y$.
\item Adapt the proof to $\sqrt{m^2+1}$, $m\ge1$. \emph{Hint:} from $(m,1)$ use $(p,q)\mapsto(mp+(m^2+1)q,\,p+mq)$. Then $p^2-(m^2+1)q^2$ changes sign and consecutive circles touch.
\item Is a semicircle essential? \emph{Hint:} if $|x-\alpha|\le Ky$, the disc test follows from $0<y<2\rho/(K^2+1)$.
\item The chain uses the values $\pm1$ of $x^2-2y^2$. At $y=1$ the same form gives the numbers $(2k+1)^2-2$, namely $7$, $23$, $47$, $79$, $119$, $167$,~\dots, which lie on a diagonal line of the Ulam spiral. Why does none of them have a factor $3$, $5$, $11$ or $13$? \emph{Hint:} $2$ is not a square modulo these primes. Modulo~$3$ the same fact turns $a^2=2b^2$ into a one-line proof that $\sqrt2$ is irrational.
\end{enumerate}

In hyperbolic terms, $\Gamma$ is a geodesic and Ford circles are horocycles, so the lemma says that a geodesic ending at $P$ enters every horodisc based there. Pi\~na~\cite{Pina} identifies the corresponding glide reflection, here $z\mapsto(\bar z+2)/(\bar z+1)$, which sends $T_n$ to $T_{n+1}$. In Springborn's proof of Markov's theorem~\cite{Spr17}, $\Gamma$ is the geodesic of $x^2-2y^2$; the denominators $5,29,169,985,\dots$ of the contact points are Markov numbers~\cite{Spr24}.

\Needspace{15\baselineskip}

\begin{flushright}\small\textbf{Oleg N. Kirillov}\\
School of Engineering, Physics and Mathematics,\\ Northumbria University, Newcastle upon Tyne NE1 8ST, UK\\
\href{mailto:oleg.kirillov@northumbria.ac.uk}{oleg.kirillov@northumbria.ac.uk}
\end{flushright}
\end{document}